\documentclass[11pt]{amsart}
\usepackage[T1]{fontenc}
\usepackage{amsmath,amssymb,mathrsfs,enumitem}
\usepackage[colorlinks=true,allcolors=blue]{hyperref}
\newcommand{\GG}{\mathbb G}

\newcommand{\PP}{\mathbb P}
\newcommand{\Aut}{\operatorname{Aut}}
\newcommand{\Supp}{\operatorname{Supp}}
\newcommand{\Spec}{\operatorname{Spec}}
\newtheorem{theorem}{Theorem}[section]
\newtheorem{lemma}[theorem]{Lemma}
\newtheorem{proposition}[theorem]{Proposition}
\newtheorem{corollary}[theorem]{Corollary}
\theoremstyle{remark}
\newtheorem{remark}[theorem]{Remark}
\theoremstyle{definition}
\newtheorem{definition}[theorem]{Definition}
\numberwithin{equation}{section}
\author{D. A. Timashev}
\author{V. S. Zhgoon}
\thanks{The research of V.~S.~Zhgoon was supported by the Russian Science Foundation (project no.~25-21-00358).}

\title[Connecting orbits in spherical varieties]{Connecting orbits in spherical varieties over arbitrary fields via one-parameter subgroups}
\begin{document}
\begin{abstract}
We study the problem of connecting orbits in spherical varieties over arbitrary fields of characteristic zero by means of one-parameter subgroups. We establish a version of the Hilbert--Mumford theorem allowing one to reach a prescribed orbit. For quasiaffine $k$-spherical varieties, we construct vector subgroups normalized by a minimal parabolic $k$-subgroup and moving nonopen $k$-dense orbits contained in the regular locus. As applications, we obtain results on the transitivity of groups generated by algebraic subgroups of the automorphism group, both on rational and on geometric points, and discuss a relative version of flexibility over non-algebraically closed fields.
\end{abstract}
\maketitle
\section{Introduction}

The classical Hilbert--Mumford theorem provides a powerful tool for studying orbit closures of reductive algebraic groups. A natural question is whether a prescribed orbit in the closure of a given orbit can be reached by means of a one-parameter subgroup. In general, the answer is negative; see the discussions on MathOverflow~\cite{MO1,MO2}. We show that the answer is affirmative for spherical varieties over an algebraically closed field. We also obtain a rational version of this result for $k$-spherical varieties over an arbitrary field $k$ of characteristic zero, provided that the prescribed orbit possesses a $k$-point.

Another motivation for this paper comes from the study of root subgroups on spherical varieties. In~\cite{AZ}, Avdeev and Zhgoon developed a construction of $B$-root subgroups moving $G$-orbits in the regular locus of a quasiaffine spherical variety. One of the key ingredients is the description of a suitable affine neighbourhood of the open $B$-orbit in a given $G$-orbit as a homogeneous vector bundle.

Although this description is essentially a consequence of the Luna slice theorem and the local structure theorem, its applicability with respect to a minimal parabolic subgroup over a non-algebraically closed field requires additional considerations. In particular, a minimal parabolic subgroup is not necessarily solvable, and its irreducible rational representations are not necessarily one-dimensional.

This leads us to consider vector subgroups normalized by a minimal parabolic $k$-subgroup $P$, rather than merely additive one-parameter subgroups. We prove that every nonopen $k$-dense $G$-orbit contained in the regular locus of a quasiaffine $k$-spherical variety can be moved by such a vector subgroup on which $P$ acts irreducibly by conjugation. In particular, there exists an additive one-parameter subgroup normalized by $P_uA$ and moving the given orbit, where $A$ is a maximal $k$-split torus in $P$ and $P_u$ is the unipotent radical of $P$.

Finally, we discuss applications of these results to transitivity properties of automorphism groups and to a relative version of flexibility over non-algebraically closed fields. We distinguish between the action on rational points and the action on geometric points. In this context, we also generalize a result of Shafarevich~\cite{Sh} on flexibility, describing the obstruction to transitivity of the group generated by additive one-parameter subgroups defined over $k$ in terms of a homogeneous space.

\section{Preliminaries}
Throughout the paper, $k$ is a field of characteristic zero, $\bar k$ is its algebraic closure, and $G$ is a connected reductive $k$-group unless otherwise specified. Fix a minimal parabolic $k$-subgroup $P$ and a maximal $k$-split torus $A\subseteq P$.

\begin{definition}
A $k$-variety $X$ is called \emph{$k$-dense} if $X(k)$ is Zariski dense in~$X$.
\end{definition}

Recall that a $G$-variety $X$ is called \emph{locally $k$-linear} if every point $x\in X(k)$ admits a $G$-stable open $k$-neighbourhood admitting a $G$-equivariant embedding over $k$ into the projective space of a finite-dimensional $G$-module defined over $k$ (cf.~\cite[Def.~4.1]{KK}).

\begin{definition}
A locally $k$-linear, $k$-dense $G$-variety $X$ is called \emph{$k$-spherical} if $P$ has an open orbit in $X$ (cf.~\cite[Def.~4.9]{KK}).
\end{definition}

\begin{definition}
Over an algebraically closed field, the \emph{colors} of a spherical $G$-variety $X$ are the $B$-stable prime divisors in $X$ that are not $G$-stable, where $B=P$ is a Borel subgroup in $G$.
\end{definition}

\begin{definition}[{cf.~\cite[Defs.~3.2--3.3]{KK}}]
A connected linear algebraic $k$-group $H$ is called \emph{quasi-elementary} if the derived subgroup of its reductive quotient $H/H_u$ is $k$-anisotropic, where $H_u$ is the unipotent radical of $H$. A reductive quasi-elementary group is called \emph{elementary}. In particular, $P$ is quasi-elementary.
\end{definition}

For a point $x\in X(k)$, we shall distinguish between its orbit $Gx$, considered as a locally closed subvariety of $X$, and its orbit $G(k)x$ under the action of the group of $k$-rational points of $G$.

Given a $k$-spherical $G$-variety $X$, denote by $X_P$ the open $P$-orbit in $X$ and by $P_X$ its normalizer in $G$. Thus
\[
P_X=\{g\in G\mid gX_P=X_P\}.
\]
The group $P_X$ is a parabolic $k$-subgroup containing $P$. Denote by $P_{X,u}$ its unipotent radical and fix a Levi subgroup $L_X$ containing $A$, so that $P_X=P_{X,u}\rtimes L_X$. For any $k$-spherical $G$-stable subvariety $Y$ of $X$, we use the analogous notation $Y_P$, $P_Y$, $P_{Y,u}$, and $L_Y$.

Given a nonzero $P$-semiinvariant function $f\in k[X]$ on an affine $G$-variety $X$, denote by $P_f$ the stabilizer in $G$ of the line $kf\subseteq k[X]$, by $P_{f,u}$ its unipotent radical, and fix a Levi subgroup $L_f$ containing $A$.

\section{Hilbert--Mumford theorem}

Throughout this section, we assume that $k$ is algebraically closed and denote by $B$ a Borel subgroup of $G$.

The following theorem is a consequence of the classical theory of spherical embeddings (see \cite[\S~4.2]{BLV} and \cite[\S~2.10]{BP}). For completeness, we give a direct geometric proof based on the local structure theorem.

\begin{theorem}
Let $X$ be a spherical $G$-variety and let $Y_0$ be a $G$-orbit in $X$. Then for any point $x$ in the open $G$-orbit in $X$ there exists a one-parameter subgroup $\lambda\colon\GG_m\to G$ such that
\[
\lim_{t\to0}\lambda(t)x\in Y_0.
\]
\end{theorem}
\begin{proof}
Clearly, it suffices to find a point $x$ in the open $G$-orbit for which such a one-parameter subgroup exists. Passing to the normalization of $X$, we may assume that $X$ is normal. We may also assume that $Y_0$ is not the open $G$-orbit in $X$.

Let $\pi\colon\widetilde X\to X$ be the normalized blow-up of $X$ along the closure of $Y_0$. Fix a prime divisor $E$ in $\pi^{-1}(\overline{Y_0})$ dominating $\overline{Y_0}$. Note that $E$ is $G$-stable and the open $G$-orbit in $E$ is mapped by $\pi$ onto $Y_0$.

Removing from $\widetilde X$ all $G$-orbits except the open $G$-orbit in $\widetilde X$ and the open $G$-orbit in $E$, we may assume that $\widetilde X$ consists of two $G$-orbits, one open and the other closed of codimension one. Since $\widetilde X$ is normal, it is smooth. In particular, all its colors are Cartier divisors.

Let $D_1,\ldots,D_s$ be the colors of $\widetilde X$ and put $D=D_1+\cdots+D_s$.

Let $P_{\widetilde X}$ be the normalizer in $G$ of the support of $D$. Taking into account that every $B$-stable prime divisor in $\widetilde X$ is either $G$-stable or is a color, we see that $P_{\widetilde X}$ is the normalizer of the open $B$-orbit as well (since the colors are precisely the closures of the prime divisors in the complement of that orbit in the open $G$-orbit).

Applying the local structure theorem \cite[Lem.\,2.1, Thm.\,2.3, Prop.\,2.4]{Kn94} to the effective $B$-stable divisor $D$, we obtain a Levi subgroup $L_{\widetilde X}\subseteq P_{\widetilde X}$ and a closed $L_{\widetilde X}$-stable subvariety $Z\subseteq\widetilde X\setminus\Supp D$ such that the natural morphism
\[
P_{\widetilde X,u}\times Z\simeq P_{\widetilde X}\times^{L_{\widetilde X}} Z\xrightarrow{\sim}\widetilde X\setminus\Supp D
\]
is an isomorphism and the derived subgroup of $L_{\widetilde X}$ acts trivially on $Z$.

Let $L_{\widetilde X,0}$ be the kernel of the action of $L_{\widetilde X}$ on $Z$ and put $A_{\widetilde X}=L_{\widetilde X}/L_{\widetilde X,0}$. In view of the sphericity of $\widetilde X$, the variety $Z$ is an $A_{\widetilde X}$-toric variety.

Put $Z_E=Z\cap E$. Since $E$ is $G$-stable, the above isomorphism identifies $E\setminus\Supp D$ with $P_{\widetilde X,u}\times Z_E$. In particular, $Z_E$ is nonempty and meets the open $G$-orbit in $E$.

Fix a point $z_0\in Z_E$ belonging to the latter orbit. By the theory of toric varieties, there exist a point $z$ in the open $A_{\widetilde X}$-orbit in $Z$ and a one-parameter subgroup $\mu\colon\GG_m\to A_{\widetilde X}$ such that
\[
\lim_{t\to0}\mu(t)z=z_0.
\]
Replacing $\mu$ by a positive integer multiple, we can lift it to a one-parameter subgroup $\lambda\colon\GG_m\to L_{\widetilde X}$.

Clearly, $z$ belongs to the open $G$-orbit in $\widetilde X$. Taking into account that $\pi$ is $G$-equivariant, we obtain
\[
\lim_{t\to0}\lambda(t)\pi(z)=\pi(z_0)\in Y_0,
\]
which completes the proof.
\end{proof}

\section{The rational Hilbert--Mumford theorem}

\begin{theorem}\label{hm-k}
Let $X$ be a $k$-spherical $G$-variety. Let $X^\circ$ be the open $G$-orbit in $X$ and let $Y$ be a $G$-orbit defined over $k$. Assume that $Y(k)\ne\varnothing$. Then there exist a point $x\in X^\circ(k)$ and a one-parameter subgroup $\lambda\colon\GG_m\to G$ defined over $k$ such that
\[
\lim_{t\to0}\lambda(t)x\in Y.
\]
\end{theorem}
\begin{proof}
Removing $\overline Y\setminus Y$, we may assume that $Y$ is closed. Since $G(k)$ is dense in $G$, the orbit $Y$ is $k$-dense. Apply the relative local structure theorem \cite[Thm.~4.2]{KK} to $(X,Y)$. We obtain an open embedding
\[
P_{Y,u}\times R\simeq P_Y\times^{L_Y} R\longrightarrow X,
\]
where $P_Y=P_{Y,u}\rtimes L_Y$ is the normalizer of the open $P$-orbit in $Y$, $R$ is affine, and $R\cap Y$ is nonempty. The $k$-sphericity of $X$ implies that $P_Y$ has an open orbit, hence $L_Y$ has an open orbit $R^\circ$ in $R$. Moreover, $R$ is $k$-dense. Choose $z\in R^\circ(k)$. Since $R\cap Y$ is closed and $L_Y$-stable and $\overline{L_Y z}=R$, the rational Hilbert--Mumford theorem \cite[Thm.~3.6]{KK} gives a $k$-defined one-parameter subgroup $\lambda\colon\GG_m\to L_Y$ such that $\lim_{t\to0}\lambda(t)z\in R\cap Y$. The point $z$ belongs to $X^\circ$, which proves the assertion.
\end{proof}

\begin{proof}[Alternative proof when $Y\subseteq X^{\operatorname{reg}}$]
We may assume that $Y\ne X^\circ$. Removing from $X$ the singular locus and the boundary $\overline Y\setminus Y$, we may also assume that $X$ is smooth and $Y$ is closed in $X$.

Let $\pi\colon\widetilde X\to X$ be the blow-up of $X$ along $Y$ and put $E=\pi^{-1}(Y)$. Note that $\widetilde X$ is a smooth $k$-spherical $G$-variety. Since $G(k)$ is Zariski dense in $G$ and $Y(k)\ne\varnothing$, the orbit $Y$ is $k$-dense. As $E$ is the projectivization of the normal bundle of $Y$ in $X$, the divisor $E$ is $k$-dense as well.

Applying the local structure theorem \cite[Thm. 4.2]{KK} to the pair $(\widetilde X,E)$, we obtain the parabolic $k$-subgroup $P_E=P_{E,u}\rtimes L_E$ of $G$ and an affine $L_E$-stable $k$-subvariety $R\subseteq\widetilde X$ such that the natural morphism
\[
P_{E,u}\times R\simeq P_E\times^{L_E} R\longrightarrow\widetilde X
\]
is an open embedding and $R\cap E$ is nonempty.

Since $\widetilde X$ is $k$-spherical and $P_E$ contains a minimal parabolic $k$-subgroup of $G$, the group $P_E$ has an open orbit in $\widetilde X$. It follows that $L_E$ has an open orbit $R^\circ$ in $R$. Moreover, the $k$-density of $\widetilde X$ implies that of $R$.

Fix a point $z\in R^\circ(k)$. Since $R\cap E$ is a nonempty closed $L_E$-stable subvariety of $R$ and $\overline{L_E z}=R$, by \cite[Thm. 3.6]{KK} there exists a one-parameter subgroup $\lambda\colon\GG_m\to L_E$ defined over $k$ such that
\[
z_0:=\lim_{t\to0}\lambda(t)z\in R\cap E.
\]
Taking into account that $\pi$ is $G$-equivariant and $z$ belongs to the open $G$-orbit in $\widetilde X$, we obtain
\[
\lim_{t\to0}\lambda(t)\pi(z)=\pi(z_0)\in Y,
\]
which completes the proof.
\end{proof}

\begin{remark}
Without the regularity assumption along $Y$, the exceptional divisor may have no $k$-dense irreducible component. For instance, let $k=\mathbb R$ and consider the normal affine surface
\[
X=\{x^2+y^2=z^3\}\subseteq\mathbb A^3_{\mathbb R}.
\]
It is a $k$-spherical variety for $G=\mathrm{SO}_2\times\GG_m$, where the first factor acts by rotations in the $(x,y)$-plane and the second by $(x,y,z)\mapsto(t^3x,t^3y,t^2z)$. The exceptional divisor of the blow-up of the origin is
\[
E=\{x^2+y^2=0\}\subseteq\PP^2_{\mathbb R}.
\]
Its two geometric irreducible components are interchanged by complex conjugation, and $E(\mathbb R)=\{[0:0:1]\}$. In particular, $E$ is not $k$-dense.
\end{remark}

\section{Semiinvariants and slices}
\begin{lemma}[{\cite[Prop.~3.10]{KK}}]\label{quasielementary-semiinvariant}
Let $H$ be a connected quasi-elementary $k$-group acting on an affine $k$-dense $k$-variety $Z$. Then every nonzero $H$-stable ideal $I\subseteq k[Z]$ contains a nonzero $H$-semiinvariant defined over $k$.
\end{lemma}

\begin{lemma}\label{func-k}
Suppose $X$ is an irreducible affine $G$-variety over $k$ and $Y_0\subset X$ is a proper $G$-stable closed $k$-subvariety. Let $Y$ be an irreducible $G$-stable locally closed $k$-dense $k$-subvariety of $X$ not contained in $Y_0$ and let $D_Y\subset Y$ be a proper $P$-stable closed $k$-subvariety. Then there is a $P$-semiinvariant function $f\in k[X]$ vanishing on $Y_0\cup D_Y$ and not vanishing identically on~$Y$.
\end{lemma}
\begin{proof}
Let $\overline Y$ (resp. $\overline D_Y$) be the closure of $Y$ (resp. $D_Y$) in $X$. Consider the natural $G$-equivariant surjective map
\[
\pi\colon k[X]\to k[\overline Y]
\]
given by restricting functions. Put
\[
J=\pi(I_X(Y_0))\cap I_{\overline Y}(\overline D_Y),
\]
where $I_T(S)$ denotes the vanishing ideal of $S$ in $k[T]$. Since neither $Y_0$ nor $\overline D_Y$ contains $Y$, both ideals in the right-hand side are nonzero. Taking into account that $k[\overline Y]$ is a domain, we obtain $J\ne 0$.

Since $J$ is $P$-stable and $\overline Y$ is $k$-dense, Lemma~\ref{quasielementary-semiinvariant} yields a nonzero $P$-semiinvariant $\bar f\in J$. By complete reducibility of rational $G$-modules, there exists a $G$-equivariant section $\sigma\colon\pi(I_X(Y_0))\to I_X(Y_0)$ of the restriction of $\pi$. The function $f=\sigma(\bar f)$ is a $P$-semiinvariant belonging to $I_X(Y_0)$. As $\pi(f)=\bar f$, the function $f$ has all the desired properties.
\end{proof}

An open subset $U$ of an affine $G$-variety $X$ is called \emph{saturated} if $U=q^{-1}(q(U))$, where $q\colon X\to X/\!\!/G=\Spec k[X]^G$ is the categorical quotient morphism. A $G$-equivariant morphism $\varphi\colon X_1\to X_2$ of affine $G$-varieties is called \emph{excellent} if the induced morphism of quotients $\varphi/\!\!/G:X_1/\!\!/G\to X_2/\!\!/G$ is \'etale and the square formed by $\varphi$, $\varphi/\!\!/G$, and the quotient morphisms is Cartesian (cf.~\cite[\S~6.2]{PV}).

\begin{proposition}\label{luna-bundle-k}
Let $G$ be a reductive $k$-group (not necessarily connected), and let $X$ be a geometrically irreducible affine $G$-variety. Let $Y\subseteq X^{\operatorname{reg}}$ be a geometrically closed $G$-orbit and fix a point $z\in Y(k)$. Put $H=G_z$ and $N_z=T_zX/T_zY$. Then the following conditions are equivalent:
\begin{enumerate}[label=\textup{(\alph*)},ref=\textup{\alph*}]
\item $Y$ is the unique geometrically closed $G$-orbit in $X$;
\item $k[N_z]^H=k$.
\end{enumerate}
If either condition holds, there is a $G$-equivariant $k$-isomorphism $G\times^H N_z\to X$ restricting on the zero section to the natural isomorphism $G/H\to Y$.
\end{proposition}
\begin{proof}
The assertion over an algebraically closed field is used in~\cite{AZ}. We recall the standard argument from the Luna slice theorem (see~\cite[\S\S~II.2, III.1]{Lu73} and~\cite[Thms.~6.4, 6.7]{PV}) to emphasize that the isomorphism is defined over $k$. The stabilizer $H$ is reductive since $Y$ is closed. Embed $X$ into a finite-dimensional $G$-module $V$. By complete reducibility, choose an $H$-stable complement $N$ to $T_zY$ in $T_zX$ and an $H$-stable complement $C$ to $T_zX$ in $V$, both defined over $k$. Put $\widetilde N=N\oplus C$, so that $V=T_zY\oplus\widetilde N$. The intersection $S=X\cap(z+\widetilde N)$ gives a slice through $z$, and projection along $C$ onto $N\simeq N_z$ gives an $H$-equivariant morphism $S\to N_z$. Applying the slice theorem (and descending the excellent property from $\bar k$), after shrinking to suitable saturated affine neighbourhoods we obtain excellent morphisms
\[
G\times^H N_z\ \longleftarrow\ G\times^H S\ \longrightarrow\ X,
\]
where the targets are understood to be the indicated neighbourhoods of the distinguished orbits. Both squares formed with the categorical quotient maps are Cartesian, and the induced maps on the quotients are \'etale.

Suppose (a) holds. Then $X/\!\!/G=\operatorname{Spec}k$, so the saturated neighbourhood on the right is all of $X$. The quotient $S/\!\!/H$ is \'etale over $k$ and contains the rational point given by $z$. Restricting to this open and closed point and its inverse image, we may assume that $S/\!\!/H=\operatorname{Spec}k$. The Cartesian square on the right identifies $G\times^H S$ with $X$. The \'etale map from this rational point to $N_z/\!\!/H$ has open image. Since $N_z/\!\!/H$ is geometrically irreducible, it follows that this quotient is $\operatorname{Spec}k$. This proves (b). The saturated neighbourhood on the left is therefore the whole associated bundle, and its Cartesian square yields the desired isomorphism.

Conversely, if (b) holds, the same argument starting with the left-hand quotient shows that $X/\!\!/G=\operatorname{Spec}k$ and gives the desired isomorphism. Here geometric irreducibility of $X$ ensures geometric irreducibility of its quotient. In particular, (a) holds.
\end{proof}

\section{Moving orbits by vector subgroups}
\begin{theorem}\label{moving-orbits-k}
Suppose that $X$ is a quasiaffine $k$-spherical $G$-variety, $C\subset X$ is a closed $G$-stable $k$-subvariety, and $Y\subset X\setminus C$ is a nonopen $k$-dense $G$-orbit contained in the regular locus of $X$. Then there exists a vector subgroup $W\subseteq\operatorname{Aut}(X)$ defined over $k$ and normalized by $P$ such that the conjugation action of $P$ on $W$ is irreducible over $k$, $W$ fixes $C$ pointwise, and every nontrivial one-dimensional vector subgroup of $W$ moves $Y$.

In particular, there exists a $\GG_a$-subgroup of $\operatorname{Aut}(X)$ defined over $k$, normalized by $P_uA$, and moving $Y$.
\end{theorem}

\begin{proof}
Choose an affine $G$-variety $\widehat X$ containing $X$ as a $G$-stable open subvariety, defined over $k$. Such an embedding is obtained by taking a finite-dimensional $G$-stable space of regular functions containing the coordinates of a quasiaffine embedding and taking the closure of its image. Put $\partial X=\widehat X\setminus X$. All closures below are taken in $\widehat X$.

Since $Y$ is $k$-dense, it is $k$-spherical by~\cite[Cor.~4.14]{KK}. Thus there is an open $P$-orbit $Y_P$ in $Y$. Applying Lemma~\ref{func-k} with $Y_0=\partial X\cup\overline C\cup(\overline Y\setminus Y)$ and $D_Y=Y\setminus Y_P$, we obtain a $P$-semiinvariant $f\in k[\widehat X]$ such that $\widehat X_f=X_f\subseteq X$ and $\overline Y\cap X_f=Y_f=Y_P$. In particular, $Y_P$ is closed in $X_f$.

Recall that $f=\sigma(\bar f)$, where $\bar f=f|_{\overline Y}$ and $\sigma$ is the $G$-equivariant section constructed in the proof of Lemma~\ref{func-k}. Since $\bar f$ is invertible on the homogeneous $P_Y$-variety $Y_P$, Rosenlicht's lemma (see~\cite[Thm.~3.1]{PV}) implies that $\bar f$ is a $P_Y$-semiinvariant. Conversely, the stabilizer of the line $k\bar f$ preserves~$Y_P$. Hence
\[
P_f=\operatorname{Stab}_G(k\bar f)=P_Y.
\]

Applying the local structure theorem to $f$ (cf.~\cite[proof of Thm.~4.2]{KK} and~\cite[Thm.~2.3]{Kn94}), we obtain an affine $L_Y$-stable subvariety $Z\subseteq X_f$ and a $P_Y$-equivariant isomorphism
\[
P_{Y,u}\times Z\simeq P_Y\times^{L_Y}Z\xrightarrow{\sim}X_f.
\]

Put $Z_Y=Z\cap Y$. Since $Y_P$ is a single $P_Y$-orbit closed in $X_f$, the subvariety $Z_Y$ is a single closed $L_Y$-orbit in $Z$. Moreover, $Z_Y$ is $k$-dense, as follows from the $k$-density of $Y_P\simeq P_{Y,u}\times Z_Y$. Since $P_Y$ contains $P$, it has an open orbit in~$X_f$. Thus $L_Y$ has an open orbit in $Z$, whence $\bar k[Z_{\bar k}]^{(L_Y)_{\bar k}}=\bar k$. It follows that $Z_Y$ is the unique geometrically closed $L_Y$-orbit in $Z$. Finally, $Z$ is smooth along $Z_Y$, since $X$ is smooth along $Y$.

Fix $z\in Z_Y(k)$ and put $H=(L_Y)_z$ and $N_z=T_zZ/T_zZ_Y$. By Proposition~\ref{luna-bundle-k}, there is an $L_Y$-equivariant $k$-isomorphism $Z\simeq L_Y\times^H N_z$. Combining the above isomorphisms, we obtain a $P_Y$-equivariant $k$-isomorphism
\[
X_f\simeq P_Y\times^H N_z=:\mathcal N
\]
identifying $Y_f$ with the zero section of the $P_Y$-linearized vector bundle $p\colon\mathcal N\to P_Y/H$. Since $Y$ is not open in $X$, this bundle has positive rank.

Consider the rational $P$-module $\Gamma=H^0(P_Y/H,\mathcal N)$. Since $P_Y/H\simeq Y_f$ is affine, $\Gamma\ne0$. Fix a nonzero finite-dimensional irreducible $P$-submodule $W_0\subseteq\Gamma$. For each $s\in W_0$, the fiberwise translations $v\mapsto v+t s(p(v))$ define a locally nilpotent derivation $\delta_s$ of $k[X_f]$. The map $s\mapsto\delta_s$ is linear, injective, and $P$-equivariant, and the derivations $\delta_s$ commute pairwise.

We claim that $\delta_s(f)=0$ for all $s\in W_0$. Indeed, $f$ is invertible on $\mathcal N$, and its restriction to every geometric fiber of $p$ is an invertible polynomial on an affine space, hence constant. Thus $f$ is preserved by all fiberwise translations.

Choose a basis of $W_0$ and a finite set of algebra generators of $k[\widehat X]$. Clearing denominators on these generators, we find an integer $n\geq 1$ such that
\[
f^{n-1}\delta_s(k[\widehat X])\subseteq k[\widehat X]\qquad(s\in W_0).
\]
Put $\widetilde\delta_s=f^n\delta_s$. Since $\delta_s(f)=0$, the derivations $\widetilde\delta_s$ are locally nilpotent and commute pairwise. Their exponentials define an action of the vector group of $W_0$ on $\widehat X$ over $k$. This action fixes the zero locus of $f$ pointwise, since $\widetilde\delta_s(k[\widehat X])\subseteq f k[\widehat X]$. In particular, it fixes $\partial X$ and $C$ pointwise and restricts to an action on $X$.

Let $\chi$ be the $P$-weight of $f$. The space of derivations $\widetilde\delta_s$ is isomorphic as a $P$-module to $W_0\otimes k_{n\chi}$, where $k_{n\chi}$ denotes the one-dimensional $P$-module of weight $n\chi$, and is therefore irreducible. The action of the vector group $W_0$ on $X$ defined above is effective: on $X_f$ a nonzero parameter gives a nonzero fiberwise translation, since $f$ is invertible there. Denote the resulting $P$-normalized vector subgroup of $\operatorname{Aut}(X)$ by $W$. Every nonzero parameter moves the zero section at some point, and hence every nontrivial one-dimensional vector subgroup of $W$ moves $Y$.

Finally, the normal unipotent subgroup $P_u$ acts trivially on the irreducible $P$-module $W$. Taking an $A$-weight line defined over $k$ in $W$ yields the desired $P_uA$-normalized $\GG_a$-subgroup.
\end{proof}

\section{Transitivity and relative flexibility}
\begin{corollary}\label{rational-orbits}
Let $X$ be a quasiaffine $k$-spherical $G$-variety and let $X^\circ$ be its open $G$-orbit. Denote by $\mathfrak G_k(X)$ the subgroup of $\Aut_k(X)$ generated by $G(k)$ and the $k$-points of all $P_uA$-normalized $\GG_a$-subgroups defined over $k$. Then every $\mathfrak G_k(X)$-orbit in $X^{\operatorname{reg}}(k)$ meets $X^\circ(k)$. In particular,
\[
\bigl|\mathfrak G_k(X)\backslash X^{\operatorname{reg}}(k)\bigr|
\leq \bigl|G(k)\backslash X^\circ(k)\bigr|.
\]
\end{corollary}
\begin{proof}
Fix a $\mathfrak G_k(X)$-orbit $\mathcal O$ and choose $x\in\mathcal O$ such that $\dim Gx$ is maximal. Put $Y=Gx$ and suppose that $Y\ne X^\circ$. Since $G(k)$ is dense in $G$, the orbit $G(k)x$ is dense in $Y$. In the notation of the proof of Theorem~\ref{moving-orbits-k}, we may thus replace $x$ by a point of $G(k)x\cap Y_f$ at which a nonzero $A$-weight section from $W_0$ does not vanish. A translation corresponding to this section sends $x$ to a rational point $x'$ outside the zero section of $P_Y\times^H N_z$. Since $k[N_z]^H=k$, every nonzero geometric point of $N_z$ has a positive-dimensional $H$-orbit (otherwise its orbit would be closed). Hence $\dim P_Yx'>\dim(P_Y/H)=\dim Y$, and consequently $\dim Gx'>\dim Gx$. As $x'\in\mathcal O$, this is a contradiction.
\end{proof}

\begin{theorem}\label{geometric-orbits-k}
Let $X$ be a quasiaffine $k$-spherical $G$-variety. Let $\mathfrak G$ be the subgroup of $\operatorname{Aut}(X_{\bar k})$ generated by $G(\bar k)$ and the $\bar k$-points of all $P_uA$-normalized $\GG_a$-subgroups defined over $k$. Then all $G$-orbits contained in the regular locus of $X$ and possessing $k$-points are contained in a single $\mathfrak G$-orbit.
\end{theorem}
\begin{proof}
By Corollary~\ref{rational-orbits}, every $G$-orbit contained in the regular locus of $X$ and possessing a $k$-point meets the $\mathfrak G$-orbit containing the open $G$-orbit in~$X$. Since $\mathfrak G$ contains $G(\bar k)$, the assertion follows.
\end{proof}

\begin{remark}
The union of all $G$-orbits contained in the regular locus of $X$ and possessing $k$-points need not be $\mathfrak G$-stable. An example is provided by $k=\mathbb R$, $G=R_{\mathbb C/\mathbb R}\mathbb G_m$, and $X=R_{\mathbb C/\mathbb R}\mathbb A^1$, where $G$ acts on $X$ by multiplication.
\end{remark}

The following proposition describes the obstruction to transitivity (cf.~\cite[Prop.~6]{Sh}).

\begin{proposition}\label{homogeneous-quotient}
Let $H$ be a connected linear algebraic $k$-group acting on a geometrically irreducible $k$-variety $X$. Let $\mathfrak S$ be the subgroup of $\operatorname{Aut}(X_{\bar k})$ generated by the $\bar k$-points of all $\GG_a$-subgroups defined over $k$. Assume that $X^{\operatorname{reg}}(k)\ne\varnothing$ and that $\langle H(\bar k),\mathfrak S\rangle$ acts transitively on $X^{\operatorname{reg}}(\bar k)$. Then there exists a closed $k$-subgroup $K\subseteq H$ and an $H$-equivariant $k$-morphism
\[
\pi\colon X^{\operatorname{reg}}\to H/K
\]
whose geometric fibers are precisely the $\mathfrak S$-orbits. Moreover, $K$ contains the elementary radical $H^{\mathrm{el}}$ of $H$, i.e., the normal $k$-subgroup generated by all $k$-subgroups of $H$ isomorphic to $\GG_a$ (see \cite[\S~3]{KK}). In particular, $H/K$ is a homogeneous space of the elementary reductive $k$-group $H/H^{\mathrm{el}}$.
\end{proposition}
\begin{proof}
Fix a point $x\in X^{\operatorname{reg}}(k)$ and let $Y$ be its $\mathfrak S$-orbit. Since $\mathfrak S$ is algebraically generated, its orbit $Y$ is locally closed (see~\cite{AFKKZ}). Moreover, since the generating subgroups are defined over $k$ and $x\in X(k)$, the orbit $Y$ is Galois-stable and hence defined over $k$.

We claim that every element $h\in H(\bar k)$ maps $\mathfrak S$-orbits to $\mathfrak S$-orbits, i.e., $h(\mathfrak S p)=\mathfrak S(hp)$ for every $p\in X^{\operatorname{reg}}(\bar k)$. The group $H(k)$ normalizes $\mathfrak S$. For any geometric point $p$ and any finite product $U_1\cdots U_m$ of additive subgroups generating $\mathfrak S$, we have
\[
h^{-1}U_1\cdots U_m hp\subseteq\overline{\mathfrak S p}\qquad(h\in H(k)).
\]
By density of $H(k)$ in $H$ and regularity of the action, this inclusion holds for all $h\in H(\bar k)$. Consequently,
\[
\overline{\mathfrak S(hp)}\subseteq h\overline{\mathfrak S p}.
\]
Applying the same argument to $h^{-1}$ and $hp$ gives the reverse inclusion, hence equality. For any $q\in\mathfrak S p$ we obtain
\[
\overline{\mathfrak S(hq)}=h\overline{\mathfrak S q}=h\overline{\mathfrak S p}=\overline{\mathfrak S(hp)}.
\]
Two locally closed $\mathfrak S$-orbits with the same irreducible closure coincide, since both are open in that closure. Thus $hq\in\mathfrak S(hp)$ and $h(\mathfrak S p)\subseteq\mathfrak S(hp)$. Applying this inclusion to $h^{-1}$ gives the desired equality.

Let $K$ be the normalizer of $Y$ in $H$. This is a closed $k$-subgroup: over $\bar k$ it is the normalizer of the closure of $Y$, since $Y$ is open in its closure and distinct translates of $Y$ are disjoint.

Consider the natural morphism
\[
\varphi\colon H\times^K Y\to X^{\operatorname{reg}},\qquad [h,y]\mapsto hy.
\]
By the transitivity assumption, $\varphi$ is surjective. Moreover, distinct geometric fibers of the natural projection $H\times^K Y\to H/K$ are mapped isomorphically onto distinct $\mathfrak S$-orbits. Hence $\varphi$ is bijective on geometric points. Since $X^{\operatorname{reg}}$ is normal and $\operatorname{char}k=0$, it follows from Zariski's Main Theorem that $\varphi$ is an isomorphism. The required morphism $\pi$ is obtained from the natural projection $H\times^K Y\to H/K$.

By definition, the image of $H^{\mathrm{el}}(\bar k)$ in $\operatorname{Aut}(X_{\bar k})$ is contained in $\mathfrak S$. Hence $H^{\mathrm{el}}\subseteq K$. The subgroup $H^{\mathrm{el}}$ is normal in $H$ and contains its unipotent radical and all the $k$-isotropic almost $k$-simple factors of the derived subgroup of a Levi subgroup. Thus $H/H^{\mathrm{el}}$ is elementary reductive, and $H/K\simeq (H/H^{\mathrm{el}})/(K/H^{\mathrm{el}})$.
\end{proof}

\begin{remark}
Under the assumptions of Proposition~\ref{homogeneous-quotient}, the group $\mathfrak S$ acts transitively on $X^{\operatorname{reg}}(\bar k)$ if and only if $H/K$ is a point. If $H/H^{\mathrm{el}}$ is a torus, the latter condition is equivalent to $\bar k[X_{\bar k}^{\operatorname{reg}}]^\times=\bar k^\times$. Indeed, if $H/K$ is a positive-dimensional torus over $\bar k$, its nonconstant characters pull back to nonconstant invertible functions. Conversely, every invertible regular function is constant along each additive subgroup orbit, since $\bar k[\mathbb A^1]^\times=\bar k^\times$, and hence is constant if $\mathfrak S$ acts transitively. This equivalence may not hold if $H/H^{\mathrm{el}}$ has a nontrivial anisotropic semisimple part.
\end{remark}

\bigskip
\noindent\textbf{D. A. Timashev}\par
\noindent\small Lomonosov Moscow State University, Faculty of Mechanics and Mathematics, Department of Higher Algebra, 119991 Moscow, Russia\par
\noindent Moscow Center of Fundamental and Applied Mathematics, 119991 Moscow, Russia\par
\medskip
\noindent\textbf{V. S. Zhgoon}\par
\noindent Moscow Institute of Physics and Technology (National Research University), Dolgoprudny, Moscow Region, Russia\par
\noindent HSE University, Moscow, Russia\par
\noindent Scientific Research Institute for System Analysis of the National Research Centre ``Kurchatov Institute'', Moscow, Russia\par

\end{document}